\documentclass[11pt]{article}

\usepackage[utf8]{inputenc}
\usepackage[T1]{fontenc}
\usepackage{lmodern}
\usepackage[a4paper,margin=3cm]{geometry}
\usepackage{amsmath,amssymb,amsfonts,amsthm}
\usepackage{microtype}
\usepackage{url}
\usepackage[colorlinks=true,linkcolor=blue,citecolor=blue,urlcolor=blue]{hyperref}
\hypersetup{pdftitle={Dense multiple values with a directionally full branch germ in Peano fillings},pdfauthor={Nadir Maaroufi}}

\numberwithin{equation}{section}
\theoremstyle{plain}
\newtheorem{theorem}{Theorem}[section]
\newtheorem{proposition}[theorem]{Proposition}
\newtheorem{lemma}[theorem]{Lemma}

\newtheorem{mainthm}{Theorem}

\theoremstyle{definition}
\newtheorem{definition}[theorem]{Definition}
\newtheorem{remark}[theorem]{Remark}
\newtheorem{problem}[theorem]{Problem}

\DeclareMathOperator{\Tan}{Tan}

\DeclareMathOperator{\interior}{int}
\DeclareMathOperator{\rk}{rk}
\DeclareMathOperator{\diam}{diam}
\DeclareMathOperator{\dist}{dist}
\newcommand{\R}{\mathbb{R}}
\newcommand{\RP}{\mathbb{RP}^{n-1}}
\newcommand{\locbox}{\overline{\dim}_{B,\mathrm{loc}}}
\newcommand{\dimBox}{\overline{\dim}_{B}}
\newcommand{\dimcross}{\dim_{\times}}
\newcommand{\ext}{\operatorname{ext}}

\providecommand{\subjclass}[1]{%
  \par\medskip\noindent\textbf{2020 Mathematics Subject Classification.} #1}
\providecommand{\keywords}[1]{%
  \par\noindent\textbf{Keywords.} #1}

\title{Dense multiple values with a directionally full branch germ\\ in Peano fillings}

\author{Nadir Maaroufi\\
International University of Rabat, TICLab, Sala Al Jadida, 11100, Morocco\\
\texttt{nadir.maaroufi@uir.ac.ma}}

\date{}

\begin{document}

\maketitle

\begin{abstract}

Let $n\ge2$, and let $\gamma:[0,1]\to\Omega$ be a Peano filling, that is, a continuous surjection onto a nonempty compact set $\Omega\subset\mathbb{R}^n$ that is the closure of its interior. We prove that every nonempty open subset of $\operatorname{int}\Omega$ contains a multiple value $z=\gamma(t)$ with the following property. For every compact parameter interval $I$ that is a neighborhood of $t$, every line through $z$ has at least one orientation that is a Bouligand tangent direction to $\operatorname{int}\gamma(I)$ at $z$. The same parameter $t$ works for all such intervals and all lines. We call this branch germ directionally full. 

In localized form, if $J=[a,b]$ is a compact interval such that $\operatorname{int}\gamma(J)\ne\emptyset$ and $\gamma(J)\subset\operatorname{int}\Omega$, then the multiple values on the frontier of $\operatorname{int}\gamma(J)$ admitting such a germ $(z,t)$ with $t\in(a,b)$ are dense in that frontier. Since $J$ is a neighborhood of $t$ and $z\notin\operatorname{int}\gamma(J)$, the selected passage has a parameter window whose image does not contain a neighborhood of its value. 

The proof combines a geometric lemma on frontiers with a Baire category argument in a compact parameter set. Point-Cross weights are suprema of local upper box dimensions of intersections with regular $C^1$ arcs of prescribed tangent line. Directional fullness implies that every line has weight one at the selected germ, and hence that the germ has Point-Cross rank $n$. This conclusion need not hold at every multiple value. We construct a Peano filling of the closed unit ball whose center is a multiple value at which every branch germ has Point-Cross rank at most one.
\end{abstract}

\subjclass{Primary 54F15, Secondary 54C05, 54E52, 28A80.}

\keywords{Space-filling curve, Peano filling, multiplicity, tangent
cone, Baire category, Point-Cross Dimension.}

\section{Introduction}
\label{sec:intro}

Throughout, \(n\ge2\), and we consider nonempty compact sets
\(\Omega\subset\R^n\) with \(\Omega=\overline{\interior_{\R^n}\Omega}\)
that admit a \emph{Peano filling}, that is, a continuous surjection
\(\gamma:[0,1]\to\Omega\). By the Hahn--Mazurkiewicz theorem, a nonempty
compact metric space is a continuous image of \([0,1]\) exactly when it is
connected and locally connected. Peano's and Hilbert's classical
constructions give examples such as the
square~\cite{Peano1890,Hilbert1891,Hahn1913,Sagan1994}. For
\(z\in\Omega\), we write \(F_z:=\gamma^{-1}(z)\) for the fiber and
\(\mu_\gamma(z):=\#F_z\) for its multiplicity.

A Peano filling cannot be injective. Otherwise \(\gamma\) would be a
homeomorphism onto \(\Omega\), and a closed ball contained in \(\Omega\)
would be homeomorphic to its preimage, which is a compact interval.
Removing an interior point disconnects the interval but not the ball,
since \(n\ge2\). This is the argument used by
Sagan~\cite[Sections~1.3 and~6.4]{Sagan1994} to prove Netto's
theorem~\cite{Netto1879}.
Classical work of
Lebesgue~\cite[Theorem~3]{Lebesgue1921Correspondences} and
Hurewicz~\cite{Hurewicz1933} relates dimension raising to fiber
multiplicities. Local covering properties are also classical, notably the
values of openness studied by D\k{e}bski and
Mioduszewski~\cite{DebskiMioduszewski1995}. Our question concerns the
geometry visible near one fixed passage through a multiple value.

More precisely, we ask whether every nonempty open subset of
\(\interior_{\R^n}\Omega\) contains a multiple value \(z\) with a
preimage \(t\) such that every parameter neighborhood of \(t\) has an
image whose interior approaches \(z\) in every unoriented direction. We
also require that some parameter neighborhood of \(t\) has an image that
does not contain a neighborhood of \(z\) in \(\R^n\). The distinction is
between approaching the value in all directions and filling a
neighborhood of it.

The Point-Cross Dimension~\cite{MaaroufiPointCross2026} provides a way to
express the resulting directional complexity. It assigns weights to
tangent lines using the local upper box dimensions of intersections with
regular \(C^1\) arcs, then aggregates these weights over independent
families of lines. Our main result is geometric and independent of that
construction. Its Point-Cross form states that one passage has weight one
in every line, persistently under shrinking parameter windows.

\subsection*{Passages, windows and cells}

A point \(t\in F_z\) is a \emph{passage} of the curve through \(z\), and
the pair \((z,t)\) is a \emph{branch germ}. A \emph{window} at \(t\) is a
compact interval \(I\subset[0,1]\) which is a neighborhood of \(t\) in
\([0,1]\). For a compact interval \(W\), its \emph{cell} is
\(G_W:=\interior_{\R^n}\gamma(W)\). A cell may be empty or disconnected.
Interiors and frontiers of subsets of \(\R^n\) are taken in \(\R^n\),
unless another ambient space is specified.

For \(A\subset\R^n\) and \(x\in\overline A\), let \(\Tan_x(A)\) be the
Bouligand tangent cone and write \(\Sigma_x(A):=\Tan_x(A)\cap S^{n-1}\).
Thus \(u\in\Sigma_x(A)\) if there are points \(a_j\in A\setminus\{x\}\)
with \(a_j\to x\) and \((a_j-x)/\|a_j-x\|\to u\). We set
\(\Sigma_x(A):=\emptyset\) when \(x\notin\overline A\).

\begin{definition}[Directionally full germ]
\label{def:full}
A branch germ \((z,t)\) is \emph{directionally full} if, for every window
\(I\) at \(t\) and every \(u\in S^{n-1}\),
\[
    u\in\Sigma_z(G_I)
    \qquad\text{or}\qquad
    -u\in\Sigma_z(G_I).
\]
\end{definition}

Thus every window cell approaches \(z\) along at least one orientation of
every line through \(z\). A branch germ is \emph{fat} if \(z\in G_I\) for
every window \(I\) at \(t\). Every fat germ is directionally full, since
the tangent cone of an open set at one of its points is the whole space.
The converse need not hold.

Following~\cite[Section~1]{DebskiMioduszewski1995}, a value
\(z\in\Omega\) is a \emph{value of openness} if, for every \(t\in F_z\)
and every window \(I\) at \(t\), the set \(\gamma(I)\) contains a
neighborhood of \(z\) relative to \(\Omega\). This agrees with the
definition using arbitrary parameter neighborhoods, because every such
neighborhood contains a window. For \(z\in\interior_{\R^n}\Omega\), being
a value of openness is equivalent to every branch germ over \(z\) being
fat.

The Hilbert curve gives a concrete example of a directionally full germ
that is not fat. Choose an orientation \(H:[0,1]\to[0,1]^2\) of the
Hilbert curve~\cite{Hilbert1891,Sagan1994} for which
\(H([0,\tfrac14])=[0,\tfrac12]^2\) and
\(H([\tfrac34,1])=[\tfrac12,1]\times[0,\tfrac12]\). At level \(k\), each
parameter interval of length \(4^{-k}\) with endpoints in
\(4^{-k}\mathbb Z\) maps onto a dyadic square of side \(2^{-k}\), with
its endpoints mapping to corners.

Let \(z=(\tfrac12,\tfrac13)\), and let \(Q_k\) be the dyadic square of
side \(2^{-k}\) immediately to the left of \(x=\tfrac12\) that contains
\(z\). These squares are nested. The recursive construction of \(H\)
gives nested parameter intervals \(I_k\) with \(I_1=[0,\tfrac14]\),
\(|I_k|=4^{-k}\), and \(H(I_k)=Q_k\). Their intersection is a singleton
\(\{t\}\), and \(H(t)=z\), since the diameters of the squares tend to
zero. The value \(z\) also belongs to \(H([\tfrac34,1])\), so it is
multiple.

Since \(\tfrac13\) is not dyadic, \(z\) is not a corner of any \(Q_k\).
Hence \(t\) is not an endpoint of any \(I_k\), and in particular
\(t\in(0,\tfrac14)\). Every window \(I\) at \(t\) contains \(I_k\) for
all sufficiently large \(k\). Consequently, \(Q_k\subset H(I)\) for those
\(k\).

The fractional part of \(2^k/3\) is either \(1/3\) or \(2/3\). Thus \(z\)
lies on the right edge of \(Q_k\), at distance \(2^{-k}/3\) from its
nearer horizontal side. The cell \(\interior H(I)\) therefore contains
the open half-disc centered at \(z\), of radius \(2^{-k}/3\), lying to the
left of \(x=\tfrac12\). Its tangent cone at \(z\) contains the closed left
half-plane, and therefore contains at least one unit direction along
every line through \(z\). This proves directional
fullness. The germ is not fat because \([0,\tfrac14]\) is a window at
\(t\) whose image has \(z\) on its frontier. Since \(z\) is interior to
\([0,1]^2\), it is not a value of openness.

\subsection*{Main results}

The first theorem shows that this combination of directional fullness and
failure of fatness occurs for every Peano filling, densely among its
values.

\begin{mainthm}[Dense multiple values with a directionally full germ]
\label{thm:A}
Let \(\gamma:[0,1]\to\Omega\) be a Peano filling and let
\(U\subset\interior_{\R^n}\Omega\) be nonempty and open. There exist
\(z\in U\) and \(t\in F_z\) such that \(\mu_\gamma(z)\ge2\) and \((z,t)\)
is directionally full but not fat. In particular, \(z\) is not a value of
openness.

More precisely, let \(J=[a,b]\) be a compact interval with
\(G_J\ne\emptyset\) and \(\gamma(J)\subset\interior_{\R^n}\Omega\). Then
the multiple values \(z\in\partial G_J\) admitting a directionally full
germ \((z,t)\) with \(t\in(a,b)\) are dense in \(\partial G_J\). Each such
germ is not fat, since \(J\) is a window at \(t\) and \(z\notin G_J\).
\end{mainthm}

The frontier forces multiplicity. A point \(z\in\partial G_J\) belongs to
the closed set \(\gamma(J)\), so it has a preimage in \(J\). It is also an
interior point of \(\Omega\) that does not belong to
\(\interior_{\R^n}\gamma(J)\). It can therefore be approached by points
of \(\Omega\setminus\gamma(J)\). Their preimages lie outside \(J\), and a
convergent subsequence gives a preimage of \(z\) outside the interior of
\(J\). Unless \(z\) is the image of an endpoint of \(J\), this is a second
preimage outside \(J\) (Lemma~\ref{lem:frontier-multiple}). The frontier
has no isolated points (Lemma~\ref{lem:frontier}), so removing these at
most two exceptional values does not affect density.

The directional conclusion concerns the same preimage \(t\) for every
window and every line. Allowing the preimage to vary with the line would
give a weaker statement. The theorem also gives density on the prescribed
frontier itself, without any regularity assumption on that frontier.

To state the Point-Cross form, we recall the weights defined using regular
\(C^1\) arcs. For \(E\subset\R^n\), a point \(x\), and a line
\(\xi\in\RP\), consider regular one-sided \(C^1\) arcs starting at \(x\),
tangent to \(\xi\), and meeting \(E\setminus\{x\}\) arbitrarily close to
\(x\). The weight \(\theta_x^E(\xi)\in[0,1]\) is the supremum of the local
upper box dimensions at \(x\) of their intersections with \(E\). It is set
to zero when there is no such arc. The precise definition is given in
Section~\ref{sec:point-cross}. For a branch germ \((z,t)\), define
\[
    \theta_{z,t}(\xi):=\inf_I\theta_z^{\gamma(I)}(\xi),
\]
where \(I\) ranges over the windows at \(t\). The rank
\(\rk_\gamma(z,t)\) is the largest number of linearly independent lines of
branch weight one.

\begin{mainthm}[Point-Cross form]
\label{thm:B}
If a branch germ \((z,t)\) is directionally full, then
\(\theta_{z,t}(\xi)=1\) for every \(\xi\in\RP\), and
\(\rk_\gamma(z,t)=n\). Consequently, for every Peano filling \(\gamma\) of
\(\Omega\), the set
\[
    \mathcal M(\gamma):=\bigl\{z\in\Omega:\ \mu_\gamma(z)\ge2
    \text{ and }\rk_\gamma(z,t)=n\text{ for some }t\in F_z\bigr\}
\]
is dense in \(\Omega\).
\end{mainthm}

Under the standing assumptions on \(\Omega\), density of
\(\mathcal M(\gamma)\) characterizes surjectivity among continuous maps
\(\gamma:[0,1]\to\Omega\). The converse is elementary: the compact image
of \(\gamma\) contains \(\mathcal M(\gamma)\), so it equals \(\Omega\)
whenever that set is dense.

The substantive conclusion is the existence of a single nonfat germ with
weight one in every line. At an interior value, the Point-Cross Dimension
of the full image \(\Omega\) is automatically \(n\), because \(\Omega\)
contains a ball around the value. Likewise, a fat germ automatically has
all branch weights equal to one. Theorem~\ref{thm:A} provides passages for
which some window image contains no such ball, and Theorem~\ref{thm:B}
shows that all directional weights nevertheless remain one.

Two examples in Section~\ref{sec:sharp} clarify the scope of the
conclusion. First, for every \(n\ge2\), there is a Peano filling of
\([0,1]^n\) with no simple value (Proposition~\ref{prop:no-simple}). A
simple interior value always has a fat germ and hence a directionally full
germ, but simple values need not exist. They cannot replace multiple
values in a statement valid for every filling.

Second, for every \(n\ge2\), there is a Peano filling of the closed unit
ball for which the origin is a multiple value and \(\rk_\gamma(0,t)\le1\)
for every \(t\in F_0\) (Proposition~\ref{prop:cone}). No germ over the
origin is directionally full, although the image has Point-Cross
Dimension \(n\) there. The density conclusion therefore cannot be
strengthened to a statement at every multiple value.

\subsection*{Method}

The values selected in Theorem~\ref{thm:A} belong to the meager set of
values that are not values of openness, as explained below. At every
interior value in the dense \(G_\delta\) subset supplied by the classical
openness theorem, all branch germs are fat. That theorem therefore does
not provide the passages sought here.

We apply Baire's theorem in a compact parameter set lying over a
prescribed frontier \(S=\partial G_J\). More precisely, we construct
\(K^*\subset J\) with \(\gamma(K^*)=S\). At every dyadic scale, a
parameter in \(K^*\) lies in a dyadic interval whose cell adheres to
relatively open pieces of \(S\) accumulating at its image.

For each direction in a countable dense subset of \(S^{n-1}\), each
parameter scale \(2^{-m}\), and each accuracy \(1/j\), we define an open
dense subset of \(K^*\). Openness follows from continuity. Density
combines two lemmas. The geometric lemma (Lemma~\ref{lem:geometric})
finds short chords in any prescribed direction, up to sign and a small
error, from a relatively open piece of \(S\) to a cell adhering to that
piece. Its proof uses straight lines crossing the frontier between \(G_J\)
and its exterior. The lifting lemma (Lemma~\ref{lem:lifting}) then gives a
parameter over the chosen frontier point in the same small dyadic
interval.

We also require the selected values to avoid the images of the two
endpoints of \(J\). This condition defines an open dense subset of
\(K^*\), by the lifting lemma and the absence of isolated points in \(S\).
It removes the possible exceptions to multiplicity. Baire's theorem gives
a dense set of parameters satisfying all these conditions simultaneously.

\subsection*{Relation to earlier results}

D\k{e}bski and Mioduszewski~\cite[Section~1]{DebskiMioduszewski1995} show
that the values of openness of a continuous surjection from a compact
metric space onto a metric space contain a dense \(G_\delta\) subset.
Openness here is relative to the target. Thus the values of \(\gamma\)
that are not values of openness form a meager subset of \(\Omega\).

For finite-to-one planar Peano maps with bounded multiplicity, their
result in Sections~2 and~3 states that interior values having either of
the two largest multiplicities cannot be values of openness. Their proof
uses frontiers to obtain additional preimages. Since values of openness
are dense, this gives an elementary proof of the planar case of a theorem
of Hurewicz~\cite[Theorem~II]{Hurewicz1933}, by which such a map has at
least three distinct multiplicities. Our theorem gives, in
every dimension \(n\ge2\) and without finiteness assumptions on the
fibers, a dense set of values that are not values of openness and that
admit a directionally full germ. The additional conclusion concerns all
lines at one fixed passage whose germ is not fat, with density on each
admissible frontier.

Density of values of high multiplicity is also classical. Hurewicz shows
that a continuous map with finite fibers of a compact subset of \(\R^m\)
onto a set of dimension \(m+k\), with \(k\ge1\), has values with at
least \(k+2\) preimages~\cite[p.~76]{Hurewicz1933}. The finiteness
assumption is harmless here, since an infinite fiber has at least that
many points. Applied to the restriction of
\(\gamma\) to \(\gamma^{-1}(B)\), for closed balls
\(B\subset\interior_{\R^n}\Omega\), this shows that the values of
multiplicity at least \(n+1\) are dense in \(\Omega\). Such results
count preimages. They say nothing about the directions seen by a single
passage, which is the subject of Theorem~\ref{thm:A}.

Whyburn's theorem~\cite[Theorem~2]{Whyburn1939}, recalled
in~\cite{Zarikian2022}, states that an irreducible continuous surjection
of compact metric spaces is almost one-to-one. Here irreducibility means
that no proper closed subset of the domain maps onto the target (strong
irreducibility in Whyburn's terminology), and almost one-to-one means that
the points whose fiber is a singleton are dense in the domain.

Apply this theorem to a minimal closed set \(K\subset[0,1]\) satisfying
\(\gamma(K)=\Omega\), which exists by Zorn's lemma. A singleton fiber of
\(\gamma|_K\) need not be a singleton fiber of \(\gamma\). Nevertheless,
if \(z\in\interior_{\R^n}\Omega\) has a unique preimage \(t\) in \(K\),
then \((z,t)\) is a fat germ of the original map.

Indeed, let \(I\) be a window at \(t\), and let \(I^\circ\) denote its
interior in \([0,1]\). The compact set \(K\setminus I^\circ\) contains no
preimage of \(z\). Its image therefore misses a ball
\(B(z,r)\subset\Omega\). Every point of this ball has a preimage in \(K\),
necessarily in \(I^\circ\), so \(z\in\interior_{\R^n}\gamma(I)\). This
argument produces fat germs and does not by itself establish multiplicity
at the corresponding values.

The work on dimension raising by maps with fibers of cardinality at most
two~\cite{DebskiMioduszewski1992} concerns a different restriction on the
map. Local geometry of Peano functions also appears in the study of their
pointwise H\"older regularity~\cite{JaffardNicolay2009}. Our conclusion is
qualitative. It concerns all lines at one passage, without prescribing a
rate relating parameter distance to spatial distance.

The proof of Theorem~\ref{thm:A} is independent of the Point-Cross
theory. That theory provides the interpretation in Theorem~\ref{thm:B},
using the directional weights of~\cite{MaaroufiPointCross2026} and the
local upper box dimension of~\cite{pointcsf}.

\subsection*{Organization}

Section~\ref{sec:cells} establishes the facts about cells and frontiers,
including the geometric lemma. Section~\ref{sec:proofA} proves
Theorem~\ref{thm:A}. Section~\ref{sec:point-cross} recalls the
directional weights and proves Theorem~\ref{thm:B}.
Section~\ref{sec:sharp} gives the two examples. Section~\ref{sec:higher}
asks whether higher multiplicity can be imposed at the selected values and
records a sufficient condition.

\section{Cells and frontiers}
\label{sec:cells}

We fix a Peano filling \(\gamma:[0,1]\to\Omega\). All intervals are compact
subintervals of \([0,1]\), and \(B(x,r)\) denotes an open Euclidean ball.

\subsection{Two preliminary facts}

\begin{lemma}[Small windows with nonempty cells]
\label{lem:window}
Let \(V\subset\interior_{\R^n}\Omega\) be a nonempty open set and let
\(\delta>0\). There is a compact interval \(J\) of length at most
\(\delta\) such that \(\gamma(J)\subset V\) and \(G_J\ne\emptyset\).
\end{lemma}

\begin{proof}
Choose a closed ball \(C\subset V\) with nonempty interior, and put
\(d:=\dist(C,\R^n\setminus V)>0\). By uniform continuity there is
\(\delta'\in(0,\delta]\) such that \(\diam\gamma(L)<d\) for every interval
\(L\) of length at most \(\delta'\). Cover \([0,1]\) by finitely many
compact intervals of length at most \(\delta'\).
Let \(J_1,\ldots,J_N\) be those whose image meets \(C\).
Then \(\gamma(J_i)\subset V\) for every \(i\), and
\(C\subset\bigcup_i\gamma(J_i)\) because \(\gamma\) is onto. A finite union
of closed sets with empty interior has empty interior, so some
\(\gamma(J_i)\) has nonempty interior.
\end{proof}

\begin{lemma}[Frontier values are multiple]
\label{lem:frontier-multiple}
Let \(J=[a,b]\) be an interval and let \(z\in\interior_{\R^n}\Omega\). If
\(z\in\gamma(J)\setminus G_J\) and \(z\notin\{\gamma(a),\gamma(b)\}\), then
\(\mu_\gamma(z)\ge2\).
\end{lemma}

\begin{proof}
Choose \(s\in J\) with \(\gamma(s)=z\). Then \(s\in(a,b)\). Since \(z\) is
not interior to \(\gamma(J)\) and is interior to \(\Omega\), there are
points \(w_k\in\Omega\setminus\gamma(J)\) with \(w_k\to z\).
Since \(\gamma\) is onto, choose \(s_k\)
with \(\gamma(s_k)=w_k\). Then \(s_k\notin J\), and a subsequence converges
to some \(s^*\in[0,a]\cup[b,1]\). By continuity \(\gamma(s^*)=z\), and
\(s^*\ne s\).
\end{proof}

\subsection{Closures of cells}

\begin{lemma}[Closure of the cell of a finite union]
\label{lem:cells-additive}
Let \(W,W_1,\ldots,W_k\) be compact intervals with
\(W=W_1\cup\cdots\cup W_k\). Then
\[
    \overline{G_W}=\overline{G_{W_1}}\cup\cdots\cup\overline{G_{W_k}}.
\]
\end{lemma}

\begin{proof}
One inclusion is clear. The set
\(O:=G_W\setminus\bigcup_i\overline{G_{W_i}}\) is open and
contained in \(\bigcup_i\gamma(W_i)\). If \(O\) were nonempty,
the finitely many sets \(\gamma(W_i)\cap O\), which are closed
in \(O\), would cover \(O\). At least one would therefore
have nonempty interior relative to \(O\). Since \(O\) is open
in \(\R^n\), this would give a nonempty open subset of
\(\gamma(W_i)\), hence of \(G_{W_i}\), contained in \(O\).
This contradicts the definition of \(O\).
Thus \(G_W\subset\bigcup_i\overline{G_{W_i}}\), and taking
closures gives the result.
\end{proof}

\subsection{The frontier of a cell}

We now fix an interval \(J=[a,b]\) as in Theorem~\ref{thm:A}: the cell
\(G:=G_J\) is nonempty and
\(\gamma(J)\subset\interior_{\R^n}\Omega\). Put
\[
    S:=\partial G=\overline G\setminus G,
    \qquad
    \ext:=\R^n\setminus\overline G.
\]
The set \(S\) is compact, and it is nonempty because \(G\) is a nonempty
bounded open set and \(\R^n\) is connected. Moreover
\(S\subset\overline G\subset\gamma(J)\subset\interior_{\R^n}\Omega\).
The cell \(G\) is bounded, so \(\ext\) is nonempty. The complement
of \(S\) is the disjoint union of the open sets \(G\) and \(\ext\).

\begin{lemma}[Elementary properties of the frontier]
\label{lem:frontier}
\begin{enumerate}
\item \(\interior\overline G=G\). Consequently every point of \(S\) is a
limit of points of \(\ext\).
\item \(S\) has no isolated point.
\item Every \(z\in S\setminus\{\gamma(a),\gamma(b)\}\) satisfies
\(\mu_\gamma(z)\ge2\).
\end{enumerate}
\end{lemma}

\begin{proof}
Since \(\overline G\subset\gamma(J)\), we have
\(\interior\overline G\subset\interior\gamma(J)=G\). A point of \(S\) which
is not a limit of points of \(\ext\) would be interior to \(\overline G\),
hence would belong to \(G\). This proves the first item.

Let \(p\in S\) and suppose that a punctured ball
\(B(p,r)\setminus\{p\}\) misses \(S\). This punctured ball is connected
because \(n\ge2\), so it is contained in \(G\) or in \(\ext\). In the first
case \(B(p,r)\subset\overline G\), so \(p\in\interior\overline G=G\). In the second case
\(B(p,r)\setminus\{p\}\subset\ext\), while \(p\notin G\).
Thus \(B(p,r)\cap G=\emptyset\), so
\(p\notin\overline G\). Both contradict \(p\in S\).

The third item is Lemma~\ref{lem:frontier-multiple}, since
\(S\subset\gamma(J)\setminus G\) and
\(S\subset\interior_{\R^n}\Omega\).
\end{proof}

For a compact interval \(W\subset J\), define
\[
    S_W:=S\cap\overline{G_W},
    \qquad
    S_W^{*}:=\overline{\interior_S(S_W)},
\]
where the interior and the closure are taken in \(S\). The set \(S_W\) is
the part of the frontier to which the cell of \(W\) adheres, and \(S_W^*\)
is the closure of its relative interior. This definition uses only the
relative topology of \(S\), and no regularity of \(S\) is assumed. Both sets
increase with \(W\), since \(G_W\) does,
and \(S_J=S_J^*=S\).

\begin{lemma}[Subdivision]
\label{lem:subdivision}
If \(W,W_1,W_2\) are compact intervals with
\(W=W_1\cup W_2\subset J\), then
\[
    S_W=S_{W_1}\cup S_{W_2}
    \qquad\text{and}\qquad
    S_W^*=S_{W_1}^*\cup S_{W_2}^*.
\]
\end{lemma}

\begin{proof}
The first identity is Lemma~\ref{lem:cells-additive}.
Since \(S_{W_i}\subset S_W\),
monotonicity of relative interior and closure gives
\(S_{W_i}^*\subset S_W^*\). Thus
\(S_{W_1}^*\cup S_{W_2}^*\subset S_W^*\), and it remains to prove the
reverse inclusion. Put
\(O:=\interior_S(S_W)\). The set
\(O\setminus(S_{W_1}^*\cup S_{W_2}^*)\) is open in \(S\), and it is
contained in
\(\bigcup_i\bigl(S_{W_i}\setminus\interior_S(S_{W_i})\bigr)\).
Each \(S_{W_i}\) is closed in \(S\), so
\(S_{W_i}\setminus\interior_S(S_{W_i})=\partial_S S_{W_i}\) is nowhere
dense in \(S\). Their finite union is therefore nowhere dense, and the
open set \(O\setminus(S_{W_1}^*\cup S_{W_2}^*)\) must be empty. Hence
\(O\subset S_{W_1}^*\cup S_{W_2}^*\), and the right-hand side is closed in
\(S\). Taking closures in \(S\) therefore gives
\(S_W^*\subset S_{W_1}^*\cup S_{W_2}^*\), which is the desired reverse
inclusion.
\end{proof}

\subsection{The geometric lemma}

The next lemma is the heart of the argument. It assumes no regularity
of the frontier \(S\), which may be fractal. Its key geometric input is
that a straight segment joining a point of \(G\) to a point of \(\ext\)
must meet \(S\). In the application, \(G'\) is the cell of a short
subinterval of \(J\). The chords end in \(G'\), while their other
endpoints lie on the frontier of \(G\). The lifting lemma
(Lemma~\ref{lem:lifting}) will place those frontier endpoints over the
same short parameter interval.

\begin{lemma}[Every direction is seen from the frontier]
\label{lem:geometric}
Let \(G'\subset G\) be open, let \(c\in S\) and \(\rho>0\) be such that
\[
    S\cap B(c,\rho)\subset\overline{G'},
\]
and let \(v\in S^{n-1}\), \(\varepsilon\in(0,1)\) and \(r>0\). There exist
\(z'\in S\cap B(c,\rho)\), \(y\in G'\) and \(\sigma\in\{1,-1\}\) such that
\[
    0<\|y-z'\|<r
    \qquad\text{and}\qquad
    \left\|\frac{y-z'}{\|y-z'\|}-\sigma v\right\|<\varepsilon.
\]
\end{lemma}

\begin{proof}
Put \(\rho':=\min\{\rho,r/4\}\).

\emph{First case.} Suppose that there are distinct points
\(p,q\in S\cap B(c,\rho')\) and a sign \(\sigma\) with
\(\|(q-p)/\|q-p\|-\sigma v\|<\varepsilon/2\). Since
\(q\in S\cap B(c,\rho)\subset\overline{G'}\), we can choose \(y\in G'\) so
close to \(q\) that \(\|y-p\|<2\rho'<r\) and the direction of \(y-p\) is
within \(\varepsilon/2\) of the direction of \(q-p\). Moreover \(y\ne p\),
since \(G'\subset G\) does not meet \(S\). Take \(z'=p\), which lies in
\(S\cap B(c,\rho)\).

Assume now that no such pair exists. For \(\sigma\in\{1,-1\}\), consider
the open truncated cone
\[
    C^\sigma:=\left\{c+w:\ 0<\|w\|<\rho',\
    \left\|\frac{w}{\|w\|}-\sigma v\right\|<\frac\varepsilon2\right\}.
\]
The angular condition is equivalent to
\(\langle w,\sigma v\rangle>(1-\varepsilon^2/8)\|w\|\). Since
\(\varepsilon<1\), this set of vectors is a convex cone of half-angle less
than \(\pi/2\). Every vector
in it has strictly positive projection on \(\sigma v\), so removing the
vertex \(c\) does not destroy convexity. The intersection with
\(B(c,\rho')\) is therefore convex, hence connected. A point of \(S\) in
\(C^\sigma\) would form with \(c\) a pair as in the first case. Hence
\(C^\sigma\cap S=\emptyset\), and each cone is contained in \(G\) or in
\(\ext\).

Fix \(\eta>0\) with \(\eta+4\eta/\varepsilon<\rho'\), and put
\(s:=4\eta/\varepsilon\). Then \(s>\eta\). If \(\|x-c\|<\eta\), the point
\(x':=x+\sigma sv\) satisfies \(0<s-\eta<\|x'-c\|<\eta+s<\rho'\), and the
direction of \(x'-c=\sigma sv+(x-c)\) differs from \(\sigma v\) by at most
\(2\|x-c\|/s<\varepsilon/2\). Thus
\begin{equation}\label{eq:shift}
    \|x-c\|<\eta
    \quad\Longrightarrow\quad
    x+\sigma sv\in C^\sigma .
\end{equation}

\emph{Second case.} Suppose that \(C^\sigma\subset\ext\) for some
\(\sigma\). Since \(c\in\overline{G'}\), choose \(y\in G'\) with
\(\|y-c\|<\eta\). By \eqref{eq:shift}, the segment from \(y\) to
\(y+\sigma sv\) joins a point of \(G\) to a point of \(\ext\). It
therefore meets \(S\) at a point \(z'=y+\sigma s'v\) with \(0<s'<s\).
Then \(\|z'-c\|<\eta+s<\rho'\), so \(z'\in S\cap B(c,\rho)\). The vector
\(y-z'\) has direction \(-\sigma v\), and \(0<\|y-z'\|=s'<\rho'<r\). The
conclusion holds with the sign \(-\sigma\).

\emph{Third case.} Suppose that both cones are contained in \(G\). By
Lemma~\ref{lem:frontier}, choose \(x\in\ext\) with \(\|x-c\|<\eta\). By
\eqref{eq:shift}, the points \(x+sv\) and \(x-sv\) belong to \(G\). The
two segments from \(x\) to these points meet \(S\) at points
\(z_1=x+s_1v\) and \(z_2=x-s_2v\) with \(0<s_1,s_2<s\). These are two
distinct points of \(S\cap B(c,\rho')\), and
\(z_1-z_2=(s_1+s_2)v\). They form a pair as in the first case, with
\(\sigma=1\). This contradicts the exclusion of the first case.
\end{proof}

\section{Proof of Theorem~\ref{thm:A}}
\label{sec:proofA}

We keep the interval \(J=[a,b]\), the cell \(G\) and its frontier \(S\) of
the preceding section.

\subsection{The parameter space over the frontier}

For \(k\ge0\), let \(\mathcal D_k\) be the family of the \(2^k\) closed
dyadic subintervals of \(J\) of length \(2^{-k}|J|\). Define
\[
    K^*:=\bigcap_{k\ge0}\ \bigcup_{W\in\mathcal D_k}
    \bigl(W\cap\gamma^{-1}(S_W^*)\bigr).
\]
Each \(S_W^*\) is closed in the compact set \(S\), so each set
\(W\cap\gamma^{-1}(S_W^*)\) is closed. Hence \(K^*\) is a compact subset
of \(J\). A parameter \(t\) belongs to \(K^*\) when,
at every dyadic level, some dyadic interval containing \(t\) has a cell whose closure
contains relatively open pieces of \(S\) accumulating at \(\gamma(t)\).

\begin{lemma}[Lifting]
\label{lem:lifting}
Let \(W\in\mathcal D_k\) and \(z\in S_W^*\). There is \(t\in K^*\cap W\) with
\(\gamma(t)=z\). In particular \(\gamma(K^*)=S\), and \(K^*\) is nonempty.
\end{lemma}

\begin{proof}
First, the level \(k=0\) in the definition gives
\(K^*\subset J\cap\gamma^{-1}(S)\), so \(\gamma(K^*)\subset S\).
To prove the local lifting assertion, put \(W^0=W\).
By Lemma~\ref{lem:subdivision}, one of the two halves
\(W^1\in\mathcal D_{k+1}\) of \(W\) satisfies \(z\in S_{W^1}^*\).
Iterating, we obtain nested intervals \(W^i\in\mathcal D_{k+i}\) with
\(z\in S_{W^i}^*\). Let \(t\) be their common point. Since
\(\gamma(W^i)\) is compact,
\(z\in S_{W^i}^*\subset\overline{G_{W^i}}\subset\gamma(W^i)\). Thus both
\(z\) and \(\gamma(t)\) belong to \(\gamma(W^i)\), whose diameter tends to
zero by uniform continuity of \(\gamma\), and \(\gamma(t)=z\). For the
levels below \(k\),
the dyadic ancestors \(W'\supset W\) satisfy \(S_W^*\subset S_{W'}^*\). Thus
\(t\in K^*\cap W\). Applying this assertion with \(W=J\), for which
\(S_J^*=S\), gives \(S\subset\gamma(K^*)\). This proves the equality
and nonemptiness.
\end{proof}

For \(v\in S^{n-1}\) and integers \(m,j\ge1\), let \(U(v,m,j)\) be the set of
\(t\in K^*\) for which one can find a compact interval
\[
    W\subset J\cap(t-2^{-m},t+2^{-m}),
\]
a point \(y\in G_W\) and a sign \(\sigma\in\{1,-1\}\) such that
\begin{equation}\label{eq:U}
    0<\|y-\gamma(t)\|<\frac1j
    \qquad\text{and}\qquad
    \left\|\frac{y-\gamma(t)}{\|y-\gamma(t)\|}-\sigma v\right\|<\frac1j .
\end{equation}

\begin{proposition}[Open and dense]
\label{prop:open-dense}
Each \(U(v,m,j)\) is open and dense in \(K^*\). The set
\[
    K^*_0:=\{t\in K^*:\gamma(t)\notin\{\gamma(a),\gamma(b)\}\}
\]
is also open and dense in \(K^*\).
\end{proposition}

\begin{proof}
\emph{Openness.} Fix \(t\in U(v,m,j)\) with data \(W,y,\sigma\). For
\(t'\in K^*\) close to \(t\), the compact interval \(W\) is still contained
in \((t'-2^{-m},t'+2^{-m})\), and the strict inequalities \eqref{eq:U}
persist by continuity of \(\gamma\). In particular, the positive distance
\(\|y-\gamma(t)\|\) keeps the normalized vector well defined near \(t\).
The set \(K_0^*\) is open by
continuity.

\emph{Density.} Let \(t_0\in K^*\) and \(\eta>0\). Choose \(k\) with
\(2^{-k}|J|<\min\{\eta,2^{-m}\}\), and \(W\in\mathcal D_k\) with
\(t_0\in W\) and \(\gamma(t_0)\in S_W^*\). Since \(S_W^*\) is nonempty,
so is \(\interior_S(S_W)\). Choose \(c\) in it and \(\rho>0\) with
\[
    S\cap B(c,\rho)\subset S_W\subset\overline{G_W}.
\]
Lemma~\ref{lem:geometric}, applied with \(G'=G_W\),
\(\varepsilon=\min\{1/2,1/j\}\) and \(r=1/j\), gives
\(z'\in S\cap B(c,\rho)\), \(y\in G_W\) and a
sign \(\sigma\) satisfying \eqref{eq:U} with \(\gamma(t)\) replaced by
\(z'\). The set \(S\cap B(c,\rho)\) is open in \(S\) and contained in
\(S_W\), so \(z'\in S_W^*\). Lemma~\ref{lem:lifting} gives
\(t'\in K^*\cap W\) with \(\gamma(t')=z'\). Then \(|t'-t_0|<\eta\), and
\(W\subset(t'-2^{-m},t'+2^{-m})\) because \(t'\in W\) and \(|W|<2^{-m}\).
Hence \(t'\in U(v,m,j)\). The closeness of \(t'\) to \(t_0\) follows
from lifting into the same interval \(W\). No proximity of \(c\) to
\(\gamma(t_0)\) is required.

For \(K_0^*\), the nonempty set \(\interior_S(S_W)\) is open in \(S\), which
has no isolated point by Lemma~\ref{lem:frontier}. It contains a point
\(z'\notin\{\gamma(a),\gamma(b)\}\), and the lifting lemma gives
\(t'\in K_0^*\cap W\). As before, \(|t'-t_0|<\eta\).
\end{proof}

\subsection{Conclusion}

Let \(D\subset S^{n-1}\) be countable and dense, and put
\[
    T:=K_0^*\cap\bigcap_{v\in D}\ \bigcap_{m,j\ge1}U(v,m,j).
\]
The compact set \(K^*\) is a Baire space, so by
Proposition~\ref{prop:open-dense} the set \(T\) is dense in \(K^*\).

\begin{proposition}[Properties of the selected parameters]
\label{prop:T}
For every \(t\in T\), the value \(z:=\gamma(t)\) belongs to \(S\), satisfies
\(\mu_\gamma(z)\ge2\), and the branch germ \((z,t)\) is directionally full.
\end{proposition}

\begin{proof}
We have \(z\in\gamma(K^*)=S\). Since \(t\in K_0^*\), the value \(z\) is
not \(\gamma(a)\) or \(\gamma(b)\), so \(\mu_\gamma(z)\ge2\) by
Lemma~\ref{lem:frontier}.

Let \(I\) be a window at \(t\), and let \(v\in D\). Choose \(m\) with
\(J\cap(t-2^{-m},t+2^{-m})\subset I\). For every \(j\), the membership
\(t\in U(v,m,j)\) gives an interval \(W\subset I\), a point
\(y_j\in G_W\subset G_I\) and a sign \(\sigma_j\) satisfying \eqref{eq:U}.
One sign \(\sigma\) occurs for infinitely many \(j\), and the corresponding
points \(y_j\) show that \(\sigma v\in\Sigma_z(G_I)\). The set
\(\Sigma_z(G_I)\) is closed in \(S^{n-1}\), by a diagonal argument on the
sequences that define its elements. Thus the closed set
\(\Sigma_z(G_I)\cup(-\Sigma_z(G_I))\) contains the dense set \(D\), and it
is therefore equal to \(S^{n-1}\).
\end{proof}

\begin{proof}[Proof of Theorem~\ref{thm:A}]
The second assertion follows from Proposition~\ref{prop:T}: the set \(T\)
is dense in \(K^*\), so \(\gamma(T)\) is dense in \(\gamma(K^*)=S\).
Furthermore, \(t\in T\subset K_0^*\) implies \(t\in(a,b)\). Thus \(J\)
is a window at \(t\), whereas \(\gamma(t)\in S\) does not belong to
\(G_J\). The selected germ is therefore not fat. Since
\(\gamma(t)\in S\subset\interior_{\R^n}\Omega\), the value \(\gamma(t)\) is
not a value of openness.

For the first assertion, let \(U\subset\interior_{\R^n}\Omega\) be nonempty
and open. Lemma~\ref{lem:window} gives an interval \(J\) with
\(\gamma(J)\subset U\) and \(G_J\ne\emptyset\). The second assertion
applies to \(J\). The frontier \(\partial G_J\) is nonempty and contained
in \(\gamma(J)\subset U\), so it contains such a value.
\end{proof}

\begin{remark}[The directions persist under shrinking]
\label{rem:persist}
The sets \(\Sigma_z(G_I)\) decrease when the window \(I\) shrinks. If
\((z,t)\) is directionally full, the compact set
\(\Sigma_\infty:=\bigcap_I\Sigma_z(G_I)\) contains \(u\) or \(-u\) for every
\(u\in S^{n-1}\). Indeed, if neither sign worked for all windows, there
would be windows \(I_+\) and \(I_-\) at \(t\) with
\(u\notin\Sigma_z(G_{I_+})\) and \(-u\notin\Sigma_z(G_{I_-})\), and the
window \(I_+\cap I_-\) would contradict
Definition~\ref{def:full}.
\end{remark}
\section{The Point-Cross form}
\label{sec:point-cross}

\subsection{Weights}

A \emph{regular \(C^1\) arc} at \(x\in\R^n\) with initial direction
\(u\in S^{n-1}\) is an injective map \(\sigma\in C^1([0,\delta],\R^n)\)
with \(\sigma(0)=x\), \(\sigma'(s)\ne0\) for every \(s\), and
\(\sigma'(0)=\lambda u\) for some \(\lambda>0\). Its trace is
\(\Gamma_\sigma:=\sigma([0,\delta])\). For a bounded set \(K\subset\R^n\),
let \(\dimBox(K)\) be its upper box dimension, with
\(\dimBox(\emptyset)=0\), and for \(E\subset\R^n\) put
\[
    \locbox(E,x):=\inf_{r>0}\dimBox\bigl(E\cap B(x,r)\bigr).
\]
For \(\xi\in\RP\), the directional weight of \(E\) at \(x\) is
\[
    \theta_x^E(\xi):=\sup_\sigma\ \locbox\bigl(E\cap\Gamma_\sigma,x\bigr),
\]
where \(\sigma\) ranges over the regular \(C^1\) arcs at \(x\) whose initial
direction spans \(\xi\).
Since the trace of such an arc is a Lipschitz image
of an interval, \(\theta_x^E(\xi)\in[0,1]\). An arc which does not meet
\(E\setminus\{x\}\) near \(x\) contributes zero. With regular \(C^1\)
probes, this is the weight of~\cite{MaaroufiPointCross2026}, extended by
zero to the lines which are not tangent to \(E\) at \(x\). The present
paper uses only the definition stated here. The Point-Cross Dimension
\(\dimcross(E,x)\) is the supremum of \(\sum_{\xi\in\Xi}\theta_x^E(\xi)\)
over the finite families \(\Xi\) of linearly independent lines.

\begin{definition}[Weights and rank of a branch germ]
\label{def:germ-weights}
Let \(\gamma:[0,1]\to\R^n\) be continuous, \(z=\gamma(t)\) and
\(\xi\in\RP\). Put
\[
    \theta_{z,t}(\xi):=\inf_I\ \theta_z^{\gamma(I)}(\xi),
\]
where \(I\) ranges over the windows at \(t\). The rank
\(\rk_\gamma(z,t)\) is the largest cardinality of a linearly independent
family of lines \(\xi\) with \(\theta_{z,t}(\xi)=1\).
\end{definition}

The directional weights are monotone under inclusion of window images.
Consequently, for every nested sequence of windows \(I_k\) at \(t\)
with \(|I_k|\to0\),
\[
    \theta_{z,t}(\xi)
    =\lim_{k\to\infty}\theta_z^{\gamma(I_k)}(\xi).
\]
Since
\(\gamma(I)\subset\gamma([0,1])\), we have
\(\rk_\gamma(z,t)\le\dimcross(\gamma([0,1]),z)\le n\).

\subsection{From tangent directions of a cell to weight one}

We use the realization of tangent directions by regular arcs. We include
the short proof.

\begin{lemma}[Realization]
\label{lem:realization}
Let \(A\subset\R^n\), \(x\in\overline A\) and \(u\in\Sigma_x(A)\). There is
a regular \(C^1\) arc \(\sigma\) at \(x\) with initial direction \(u\) such
that \(A\cap\sigma((0,\eta])\ne\emptyset\) for every
\(0<\eta\le\delta\), where \([0,\delta]\) is its domain.
\end{lemma}

\begin{proof}
Choose \(a_j\in A\setminus\{x\}\) with \(a_j\to x\) and
\((a_j-x)/\|a_j-x\|\to u\), and write \(a_j-x=\tau_ju+w_j\) with
\(w_j\perp u\). Then \(\tau_j>0\) for large \(j\), \(\tau_j\to0\), and
\(\varepsilon_j:=\|w_j\|/\tau_j\to0\). After passing to a subsequence we may
assume \(\tau_{j+1}\le \tau_j/2\) and \(\varepsilon_j\) nonincreasing. Then
\[
    \frac{\|w_j-w_{j+1}\|}{\tau_j-\tau_{j+1}}
    \le\frac{\varepsilon_j\tau_j+\varepsilon_{j+1}\tau_{j+1}}{\tau_j/2}
    \le3\varepsilon_j .
\]
Let \(h(s)=3s^2-2s^3\). For \(\tau\in[\tau_{j+1},\tau_j]\) set
\[
    f(\tau):=w_{j+1}+h\!\left(\frac{\tau-\tau_{j+1}}{\tau_j-\tau_{j+1}}\right)(w_j-w_{j+1}),
\]
and set \(f(0)=0\). The pieces join with zero derivative at the points
\(\tau_j\), and \(\|f'(\tau)\|\le\frac92\varepsilon_j\) on
\([\tau_{j+1},\tau_j]\).
Moreover
\(\|f(\tau)\|\le\|w_{j+1}\|+\frac92\varepsilon_j(\tau-\tau_{j+1})\le
6\varepsilon_j\tau\) on this interval. Since \(\varepsilon_j\to0\), the map
\(f\) is of class \(C^1\) on \([0,\tau_1]\), with \(f(0)=f'(0)=0\).
The map \(\sigma(\tau):=x+\tau u+f(\tau)\) is injective, because its
component along \(u\) is \(\tau\), and
\(\sigma'(\tau)=u+f'(\tau)\ne0\) because \(f'(\tau)\perp u\). It passes
through every point \(a_j\).
\end{proof}

\begin{lemma}[Tangent directions of a cell have weight one]
\label{lem:open-weight}
Let \(I\) be an interval, \(z\in\overline{G_I}\) and \(u\in\Sigma_z(G_I)\).
Then \(\theta_z^{\gamma(I)}([u])=1\).
\end{lemma}

\begin{proof}
Lemma~\ref{lem:realization}, applied to \(A=G_I\), gives a regular \(C^1\)
arc \(\sigma:[0,\delta]\to\R^n\) at \(z\) with initial direction \(u\) such
that \(G_I\cap\sigma((0,\eta])\ne\emptyset\) for every
\(0<\eta\le\delta\). Fix
\(r>0\). Choose \(\eta\) so small that \(\sigma([0,\eta])\subset B(z,r)\),
and choose \(s\in(0,\eta/2]\) with \(\sigma(s)\in G_I\).
Since \(G_I\) is
open, there is a nondegenerate interval \([s_1,s_2]\subset(0,\eta]\) around
\(s\) with \(\sigma([s_1,s_2])\subset G_I\).
Since \(\sigma'(s)\ne0\), we
may choose this interval sufficiently short that the restriction of
\(\sigma\) is bi-Lipschitz. Its image therefore has upper box dimension
one. Hence
\[
    \dimBox\bigl(\gamma(I)\cap\Gamma_\sigma\cap B(z,r)\bigr)\ge1
    \qquad\text{for every }r>0,
\]
and \(\locbox(\gamma(I)\cap\Gamma_\sigma,z)\ge1\). The reverse inequality
holds for every arc.
\end{proof}

Thus every tangent direction of the open cell gives weight one for the
window image, even when \(z\) lies on the frontier of the cell. The
realizing arc meets the cell arbitrarily close to \(z\), but no straight
segment starting at \(z\) in the prescribed direction is required to lie
in \(\gamma(I)\).

\begin{proof}[Proof of Theorem~\ref{thm:B}]
Let \((z,t)\) be directionally full, let \(\xi\in\RP\) and let \(I\) be a
window at \(t\). By Definition~\ref{def:full}, some unit vector \(u\)
spanning \(\xi\) belongs to \(\Sigma_z(G_I)\), and
Lemma~\ref{lem:open-weight} gives \(\theta_z^{\gamma(I)}(\xi)=1\). Taking
the infimum over \(I\) gives \(\theta_{z,t}(\xi)=1\). Every line has weight
one, so \(\rk_\gamma(z,t)=n\).
The realizing arc may depend on the window \(I\) and the line \(\xi\).
No interchange of the infimum over windows and the supremum over arcs
is used.

Let \(\gamma\) be a Peano filling. By Theorem~\ref{thm:A} and the first
part, every nonempty open subset of \(\interior_{\R^n}\Omega\) contains a
point of \(\mathcal M(\gamma)\). Since \(\Omega\) is the closure of its
interior, \(\mathcal M(\gamma)\) is dense in \(\Omega\).
\end{proof}

\begin{remark}[What the weights add]
Theorem~\ref{thm:A} is a statement about tangent cones of open sets and
does not involve box dimension. The weights enter when one compares the
germ with the image. At every interior value the image has Point-Cross
Dimension \(n\), whatever the parametrization. The rank
\(\rk_\gamma(z,t)\) measures how many independent lines retain weight one
at a single passage. Proposition~\ref{prop:cone} shows that this rank can
be at most one at every passage through a particular multiple value, even
though the full image has Point-Cross Dimension \(n\) there.
Theorem~\ref{thm:B} guarantees a passage of rank \(n\) at a dense set of
multiple values.
\end{remark}

\section{Limits of the conclusion}
\label{sec:sharp}

\subsection{Simple values}

Recall that a germ \((z,t)\) is fat if \(z\in G_I\) for every window \(I\)
at \(t\). Simple interior values always have such a germ.

\begin{proposition}[Simple interior values]
\label{prop:simple}
Let \(\gamma\) be a Peano filling of \(\Omega\) and let
\(z\in\interior_{\R^n}\Omega\) with \(F_z=\{t\}\). Then \((z,t)\) is fat.
\end{proposition}

\begin{proof}
Let \(I\) be a window at \(t\) and let \(O\subset I\) be a relatively open
neighborhood of \(t\). The compact set \(\gamma([0,1]\setminus O)\) does
not contain \(z\), so it misses a ball \(B(z,r)\subset\Omega\). Every point
of this ball has a preimage, which lies in \(O\). Hence
\(B(z,r)\subset\gamma(I)\).
\end{proof}

Simple interior values therefore provide directionally full germs,
but these germs are necessarily fat. Moreover, simple values cannot
supply a density statement valid for every Peano filling, since a
filling may have no simple values at all. This cannot happen for
irreducible fillings, such as the classical curves of Peano, Hilbert and
Sierpi\'nski, whose simple values form a dense \(G_\delta\) set by
Whyburn's theorem~\cite[Theorem~2]{Whyburn1939}, see
also~\cite[Section~4]{DebskiMioduszewski1995}.

\begin{proposition}[A filling without simple values]
\label{prop:no-simple}
For every \(n\ge2\) there is a Peano filling
\(\gamma:[0,1]\to[0,1]^n\) with \(\mu_\gamma(z)\ge2\) for every
\(z\in[0,1]^n\).
\end{proposition}

\begin{proof}
Let \(H:[0,1]\to[0,1]^n\) be a Peano filling. Let
\(h:[0,1]\to[0,1]\) be the piecewise linear map with
\[
    h(0)=0,\qquad h(1/3)=1,\qquad h(2/3)=0,\qquad h(1)=1,
\]
which is affine on \([0,1/3]\), \([1/3,2/3]\) and \([2/3,1]\). Each of
these intervals is mapped onto \([0,1]\). Hence every \(s\in(0,1)\) has
three preimages under \(h\), while \(h^{-1}(0)=\{0,2/3\}\) and
\(h^{-1}(1)=\{1/3,1\}\). The map \(\gamma:=H\circ h\) is a Peano filling,
and
\[
    \gamma^{-1}(z)=\bigcup_{s\in H^{-1}(z)}h^{-1}(s)
\]
is a nonempty disjoint union of sets with at least two points.
\end{proof}

The map \(h\) is not a homeomorphism. The existence of simple values
depends on the parametrization, whereas multiplicity is forced by filling
itself.

\subsection{A multiple value with no directionally full germ}

We use the angular distance on \(\RP\), defined for nonzero vectors
\(u,v\in\R^n\) by
\[
    d([u],[v])
    :=\arccos\frac{|\langle u,v\rangle|}{\|u\|\|v\|}.
\]

\begin{lemma}[Conical localization]
\label{lem:conical}
Let \(\sigma\) be a regular \(C^1\) arc at \(z\) with initial direction
\(v\). For every \(\eta>0\) there is \(r>0\) such that every
\(w\in\Gamma_\sigma\cap B(z,r)\), \(w\ne z\), satisfies
\(d([w-z],[v])<\eta\).
\end{lemma}

\begin{proof}
Since \(\sigma'(0)=\lambda v\) with \(\lambda>0\), the directions of
\(\sigma(s)-z\) converge to \(v\) as \(s\downarrow0\). Choose
\(s_0>0\) such that the angular distance is less than \(\eta\) for
\(0<s\le s_0\). The arc \(\sigma([s_0,\delta])\) is compact and omits \(z\)
by injectivity, so it lies at positive distance \(r\) from \(z\). Every
point of \(\Gamma_\sigma\cap B(z,r)\) other than \(z\) belongs to
\(\sigma((0,s_0))\).
\end{proof}

Let \(\overline{\mathbb B}\) be the closed unit ball of \(\R^n\), let
\(R:=[0,1]\times S^{n-1}\), and let
\[
    P:R\to\overline{\mathbb B},\qquad P(\rho,u):=\rho u .
\]
The space \(R\) is a Peano continuum, so the Hahn--Mazurkiewicz theorem
gives a continuous surjection \(\beta:[0,1]\to R\). The map
\(\gamma:=P\circ\beta\) is a Peano filling of \(\overline{\mathbb B}\). Its
fiber over the origin is \(F_0=\beta^{-1}(\{0\}\times S^{n-1})\), and for
\(t\in F_0\) we write \(\beta(t)=(0,u_t)\).

\begin{proposition}[Cone collapse]
\label{prop:cone}
The fiber \(F_0\) is uncountable. For every \(t\in F_0\):
\begin{enumerate}
\item for every \(\varepsilon>0\) there is a window \(I\) at \(t\) such that
every nonzero \(w\in\gamma(I)\) satisfies \(d([w],[u_t])<\varepsilon\),
\item the branch germ \((0,t)\) is not directionally full,
\item \(\theta_{0,t}(\xi)=0\) for every \(\xi\ne[u_t]\), and
\(\rk_\gamma(0,t)\le1\).
\end{enumerate}
\end{proposition}

\begin{proof}
The map \(t\mapsto u_t\) sends \(F_0\) onto \(S^{n-1}\), so \(F_0\) is
uncountable.

The set \(\{(\rho,u)\in R:d([u],[u_t])<\varepsilon\}\) is an open
neighborhood of \(\beta(t)\). By continuity of \(\beta\), it contains
\(\beta(I)\) for some window \(I\) at \(t\). If \(w=P(\rho,u)\ne0\), then
\([w]=[u]\). This proves the first item.

Take \(\varepsilon<\pi/4\) and a window \(I\) as in the first item.
Every element of \(\Sigma_0(G_I)\) spans a line within angular distance
at most \(\varepsilon\) of \([u_t]\). Since \(n\ge2\), there is a unit
vector \(u\) orthogonal to \(u_t\). Then \(d([u],[u_t])=\pi/2\), so
neither \(u\) nor \(-u\) belongs to \(\Sigma_0(G_I)\), and
Definition~\ref{def:full} fails. This proves the second item.

Let \(\xi\ne[u_t]\) and put \(\alpha:=d(\xi,[u_t])>0\). Choose a window
\(I\) as in the first item with \(\varepsilon=\alpha/3\). Let \(\sigma\) be
a regular \(C^1\) arc at the origin whose initial direction spans \(\xi\).
By Lemma~\ref{lem:conical} there is \(r>0\) such that every nonzero
\(w\in\Gamma_\sigma\cap B(0,r)\) satisfies \(d([w],\xi)<\alpha/3\). By the
triangle inequality no such point belongs to \(\gamma(I)\). Hence
\(\gamma(I)\cap\Gamma_\sigma\cap B(0,r)\subset\{0\}\), and
\(\locbox(\gamma(I)\cap\Gamma_\sigma,0)=0\). This holds for every such arc,
so \(\theta_0^{\gamma(I)}(\xi)=0\) and \(\theta_{0,t}(\xi)=0\). Only the
line \([u_t]\) can have weight one, and \(\rk_\gamma(0,t)\le1\).
\end{proof}

The origin is an interior value at which the image has Point-Cross
Dimension \(n\). No single passage has two independent lines of weight
one. The example does not contradict Theorem~\ref{thm:A}: a frontier
\(\partial G_J\) may pass through the origin, but no parameter lying over
it belongs to the dense set \(T\) of Section~\ref{sec:proofA}, by
Proposition~\ref{prop:T}.

\section{Higher multiplicity}
\label{sec:higher}

Lebesgue's classical theorem gives values of multiplicity at least
\(n+1\) for a curve filling an \(n\)-dimensional
domain~\cite[Theorem~3]{Lebesgue1921Correspondences}. By Hurewicz's
theorem~\cite{Hurewicz1933}, such values are even dense in \(\Omega\), as
recalled in the introduction. Theorem~\ref{thm:A} also gives a dense set
of multiple values admitting a directionally full germ, but these two
density statements do not imply density of their intersection.
We do not know the answer to the following question.

\begin{problem}
\label{prob:higher}
Let \(\gamma\) be a Peano filling of \(\Omega\subset\R^n\) and let
\(3\le m\le n+1\). Must the values \(z\) with \(\mu_\gamma(z)\ge m\) which
admit a directionally full branch germ be dense in \(\Omega\)?
\end{problem}

The proof of Theorem~\ref{thm:A} gives the following conditional statement
under an additional hypothesis on the fibers.

\begin{proposition}[Higher multiplicity under a fiber hypothesis]
\label{prop:conditional}
Let \(m\ge3\), and let \(J\), \(S\) and \(K^*\) be as in
Section~\ref{sec:proofA}. Suppose that there is a nonempty relatively open
set \(O\subset K^*\) such that every \(z\in\gamma(O)\) has at least \(m-1\)
preimages outside \(J\). Then some \(z\in S\) satisfies
\(\mu_\gamma(z)\ge m\) and admits a directionally full branch germ.
\end{proposition}

\begin{proof}
The dense set \(T\) of Section~\ref{sec:proofA} meets \(O\). For \(t\) in
this intersection, the germ \((\gamma(t),t)\) is directionally full by
Proposition~\ref{prop:T}, and \(\gamma(t)\) has \(m-1\) further preimages,
which lie outside \(J\) and are therefore distinct from \(t\).
\end{proof}

Without the additional fiber hypothesis, the frontier argument used in
Theorem~\ref{thm:A} guarantees at least one preimage outside \(J\) at the
selected values. It does not establish the stronger hypothesis of the
proposition: \(m-1\) preimages outside \(J\) for every value in
\(\gamma(O)\), for some nonempty relatively open set \(O\subset K^*\). Moreover, the
existence of values of higher multiplicity alone does not ensure that
their preimages meet the residual set \(T\). An additional argument is
therefore needed.

The set of values of multiplicity at least three need not have positive
codimension. Under unrestricted continuous parametrizations, it can
coincide with the entire image. To see this, replace the map \(h\) in
Proposition~\ref{prop:no-simple} by the piecewise affine map with
alternating values \(0,1,0,1,0,1\) at \(0,1/5,\ldots,1\). Every interior
value of \([0,1]\) then has five preimages, and each endpoint has three.
Composing any filling with this map makes every value at least triple.

Large fibers alone do not ensure directional fullness at any one of
their parameters. For example, let
\(\beta:[0,1]\to[0,1]\times S^1\times[0,1]\) be a continuous surjection,
and compose it with
\[
    P(\rho,u,s)=(\rho u,s)\in\R^2\times\R.
\]
The resulting curve \(\gamma:=P\circ\beta\) fills the solid cylinder.
Fix \(s_0\in[0,1]\). Every parameter \(t\in\gamma^{-1}(\{(0,s_0)\})\) has
the form \(\beta(t)=(0,u_t,s_0)\). For such a parameter, let \(L_t\) be the
plane spanned by \((u_t,0)\) and the cylinder axis. By continuity, there
is a window \(I\) at \(t\) such that \(\|u-u_t\|<1/2\) whenever
\((\rho,u,s)\in\beta(I)\). For
\(y=(\rho u,s)\in\gamma(I)\setminus\{(0,s_0)\}\),
\[
    \|\operatorname{proj}_{L_t^\perp}(y-(0,s_0))\|
    \le \rho\|u-u_t\|
    \le \tfrac12\rho
    \le \tfrac12\|y-(0,s_0)\|.
\]
The last inequality holds because \(\|y-(0,s_0)\|\ge\|\rho u\|=\rho\).
Thus every direction in \(\Sigma_{(0,s_0)}(G_I)\) has orthogonal
component of norm at most \(1/2\). A unit vector perpendicular to \(L_t\)
and its negative are therefore excluded, so the germ is not directionally
full. Each axis value \((0,s_0)\) has an uncountable fiber, since the map
\(t\mapsto u_t\) sends that fiber onto \(S^1\). This illustrates a
pointwise obstruction and does not settle Problem~\ref{prob:higher}.

\paragraph{Declaration of generative AI use.}
The author used generative AI tools to assist with the exploration of proof
strategies, critical review, bibliographic checks and the revision of the
exposition. The author
checked the arguments and is responsible for the mathematical content and
the final text.

\end{document}